\documentclass[11pt]{amsart}
\usepackage[margin=1.05in]{geometry}
\usepackage{amsmath,amssymb,amsthm,booktabs,enumitem,array,longtable}
\usepackage{xcolor}
\definecolor{RefBlue}{HTML}{004EAC}
\usepackage[colorlinks=true,urlcolor=RefBlue,citecolor=RefBlue,linkcolor=black]{hyperref}
\newtheorem{theorem}{Theorem}[section]
\newtheorem{lemma}[theorem]{Lemma}
\newtheorem{corollary}[theorem]{Corollary}
\newtheorem{proposition}[theorem]{Proposition}
\theoremstyle{definition}
\newtheorem{definition}[theorem]{Definition}
\theoremstyle{remark}

\newcommand{\OO}{\mathcal O}
\newcommand{\HH}{\mathcal H}
\newcommand{\cut}{200\,000\,000}
\newcommand{\G}{\mathrm{G}}
\newcommand{\Ss}{\mathrm{S}}
\numberwithin{equation}{section}
\newcommand{\TreePaperTitle}{AN ODD PRIME LABELING FOR ANY TREE\\AND A SHARP FEEDBACK VERTEX THRESHOLD}
\title[AN ODD PRIME LABELING FOR ANY TREE]{\TreePaperTitle}
\author{Qi Chen}
\author{Yuan Li}
\thanks{Department of Mathematics, Winston-Salem State University, Winston-Salem, NC 27110, USA. Qi Chen (\texttt{chenqi@wssu.edu}). Corresponding author: Yuan Li (\texttt{liyu@wssu.edu}).}
\hypersetup{pdftitle={AN ODD PRIME LABELING FOR ANY TREE AND A SHARP FEEDBACK VERTEX THRESHOLD},pdfauthor={Qi Chen and Yuan Li}}
\date{}
\begin{document}
\begin{abstract}
A graph of order $n$ is odd prime if its vertices can be labeled bijectively by $1,3,\dots,2n-1$ so that adjacent labels are coprime. We prove Carter and Fox's conjecture that every tree is odd prime. More generally, a bipartite graph of order $n$ is odd prime if its degree excess is at most $n$. The conclusion holds after adding up to two vertices with arbitrary neighbours, except for one configuration of order eight. In particular, every unicyclic graph is odd prime, a result that generalizes the assertion that every tree is odd prime. For $n\ge5$ the largest feedback vertex number that guarantees odd primality is exactly $\pi(2n-1)-\pi((2n-1)/3)$. For cycle rank at most eleven, odd primality is equivalent to the known necessary condition $\alpha\ge\lfloor(n+1)/3\rfloor$, and this equivalence first fails at rank twelve. The proofs combine degree-ordered labelings, explicit prime number estimates and exact computation.
\end{abstract}
\maketitle

\section{Introduction}

An \emph{odd prime labeling} of a simple graph $G$ of order $n$ is a bijection $\ell\colon V(G)\to\{1,3,\dots,2n-1\}$ with coprime labels on adjacent vertices. Such graphs are \emph{odd prime}, as are their spanning subgraphs. Prime labelings use $1,\dots,n$. Uniform primality requires a coprime labeling for every interval of $n$ consecutive positive integers~\cite{ZL}. See Gallian~\cite{Gallian} for background.

Entringer's conjecture that every tree is prime dates to about 1980 and appeared in print in 1982~\cite{TDH}. Pikhurko verified it through orders $34$~\cite{Pik} and $50$~\cite{Pik50}. Haxell, Pikhurko and Taraz~\cite{HPT} proved it for large trees. Dang Dung Ho~\cite{Ho} reports a proof for all orders. The 1999 conjecture of Seoud and Youssef~\cite{SY} for unicyclic graphs follows for large bipartite instances from~\cite[Corollary 3]{HPT} by planarity. We know of no general proof.

Prajapati and Shah~\cite[Conjecture 2.14]{PrajapatiShah} introduced odd prime labelings and conjectured that every prime graph is odd prime. Youssef and Almoreed~\cite[Conjecture 1]{YoussefAlmoreed} and Carter and Fox~\cite[Conjecture 25]{CarterFox} also stated this conjecture. Carter and Fox proved odd primality for spiders, perfect binary trees and caterpillars of maximum degree at most five, and conjectured that every tree is odd prime~\cite[Conjecture 15]{CarterFox}. Chen et al.~\cite{ChenPrisms} settle Carter and Fox's Conjecture~13 on stacked prisms.

\subsection{Results}

\begin{theorem}\label{main}
Every tree is odd prime.
\end{theorem}

Let $H$ be a bipartite graph of order $n$ with a bipartition $(A,B)$, $|A|\ge|B|=h$. Write $d(v)$ for degrees in $H$, $x_+=\max(x,0)$, and
\[
E(H)=\sum_{v\in A}(d(v)-1)_+ .
\]
Let $m$, $c$ and $r=m-n+c$ be the number of edges, the number of components and the cycle rank of $H$.

\begin{theorem}\label{general}
A bipartite graph is odd prime if $E(H)\le n$ for some bipartition with $|A|\ge|B|$. In particular it is odd prime if $h+r\le n+1$, and hence if $r\le\lceil n/2\rceil+1$.
\end{theorem}

The last two conditions follow from Lemma~\ref{excess}. Trees have $r=0$, so Theorem~\ref{general} contains Theorem~\ref{main}. For ordinary prime labelings, Haxell, Pikhurko and Taraz~\cite[Theorem 2]{HPT} treat sufficiently large bipartite graphs of bounded degeneracy satisfying a separator bound. Bipartiteness alone does not suffice: $K_{7,7}$ is not odd prime~\cite{YoussefAlmoreed}, because the labels $3,9,15,21,27,5,25,7$ are linked by common factors and would all have to lie in one class.

Write $N=2n-1$, $P=1+\pi(N)-\pi(N/3)$ and $n_*=\cut$. For $n\ge5$, $P$ is the number of labels that are coprime to all other labels (Lemma~\ref{universal}).

\begin{theorem}\label{apex}
Let $G$ be a graph of order $n$ and $U\subseteq V(G)$ a set of $t$ vertices with arbitrary neighbours. Suppose that $H=G-U$ has a bipartition $(A,B)$ with $|A|\ge|B|$ and $E(H)\le n$, degrees taken in $H$. Then $G$ is odd prime in each of the following cases.
\begin{enumerate}[label=\textup{(\roman*)}]
\item $t\le2$, except when $n=8$, $H=K_{3,3}$ and every vertex of $U$ is adjacent to every vertex of $H$.
\item $t\le3$, $4$, $10$, $20$ or $40$ and $n\ge49$, $219$, $516$, $1072$ or $3562$, respectively.
\item $217\le n\le n_*$ and $t\le n/200$.
\item $n>n_*$ and $t\le\min\{0.00119n,P-3\}$; here $P-3$ may be replaced by $P-1$ if $H$ has no four-cycle. If moreover $E(H)\le n/2$, then $t\le P-2$ suffices, and $t\le P-1$ suffices if $H$ has no four-cycle.
\end{enumerate}
\end{theorem}

In the exception in (i), $G$ is not odd prime (Lemma~\ref{cuts}). For $n\ge217$ it suffices that $t\le n/(53\log n)$. Indeed, $53\log217>200$ gives (iii) up to $n_*$. Above $n_*$, $53\log n_*>1/0.00119$ and Lemma~\ref{few}(a) give $n/(53\log n)<\min\{0.00119n,P-3\}$, as required in (iv).

\begin{corollary}\label{unicyclic}
Every unicyclic graph is odd prime. More precisely, if some vertex $u$ meets every cycle of $G$, then $G$ has an odd prime labeling with label $1$ at $u$. In particular every tree has an odd prime labeling with label $1$ at any prescribed vertex.
\end{corollary}

This is the odd counterpart of the conjecture of Seoud and Youssef; it does not settle that conjecture, which concerns the labels $1,2,\dots,n$. Let $\phi(G)$ denote the \emph{feedback vertex number}, the least number of vertices meeting all cycles.

\begin{theorem}\label{sharpfeedback}
For every $n\ge5$, the largest integer $s$ such that every graph of order $n$ with $\phi(G)\le s$ is odd prime is $s=P-1$.
\end{theorem}

Orders below five are trivial, since the labels $1,3,5,7$ are pairwise coprime. Let $\alpha$ denote the independence number and $\nu$ the largest number of vertex-disjoint cycles.

\begin{corollary}\label{cycles}
Let $G$ have order $n\ge5$ and cycle rank $r$.
\begin{enumerate}[label=\textup{(\alph*)}]
\item $G$ is odd prime if $r\le P-1$, if $r+\nu<2P$, or if $2r+n<5P$.
\item If $r\le11$, then $G$ is odd prime if and only if $\alpha\ge\lfloor(n+1)/3\rfloor$. This equivalence fails for $r=12$.
\item Every graph with $r\le5$ is odd prime. Up to isomorphism exactly $3$, $11$ and $85$ graphs of cycle rank $6$, $7$ and $8$ are not odd prime. Their orders are $5$, $8$, $11$ and $14$.
\end{enumerate}
\end{corollary}

Necessity in (b) is due to Youssef and Almoreed~\cite[Corollary 1(ii)]{YoussefAlmoreed}: the $\lfloor(n+1)/3\rfloor$ odd multiples of $3$ up to $N$ pairwise share the factor $3$, so they occupy an independent set.

\begin{corollary}\label{families}
The following graphs are odd prime:
\begin{enumerate}[label=\textup{(\alph*)}]
\item bipartite graphs with a bipartition in which one class has maximum degree at most two, among them every graph obtained from a loopless multigraph by inserting one new vertex on each edge;
\item bipartite graphs with at most $\tfrac32N_+$ edges, where $N_+$ is the number of nonisolated vertices, among them subcubic bipartite graphs, bipartite cacti, bipartite outerplanar graphs and planar bipartite graphs of girth at least six;
\item the generalized Petersen graphs $GP(s,k)$ with $s$ even and $k$ odd.
\end{enumerate}
\end{corollary}

Schroeder~\cite[Theorem 1]{Schroeder} proved that cubic bipartite graphs of orders $8$ through $64$ are prime. Part (c) settles the bipartite case of the conjecture that all generalized Petersen graphs are odd prime~\cite[Conjecture 2.13]{PrajapatiShah}, which Carter and Fox list as open for $k>2$.

\subsection{Method}
We give $U$ universal labels. In nonincreasing degree order, $A$ receives the odd multiples of $3$ (also of $5$ in the general split) in increasing order, then the heaviest remaining labels. We reserve the lightest remaining labels for $B$, placing them heaviest first, with weight $w(y)=\sum_{p\mid y}1/p$. The sum $D(y)$ of degrees of vertices in $A$ whose labels share a factor with $y$ bounds the number of forbidden vertices in $B$. Decomposing the degrees into layers converts prefix counts into bounds such as $D(y)<nR(w(y))$. Thus $nR(w)<k$ suffices for the $k$-th reserved label. We prove the rank inequalities analytically above $n_*$ using prime estimates and moments over small-prime patterns, and by exact computation for $217\le n\le n_*$. We check smaller orders directly. Lemma~\ref{greedy} uses a rank condition related to Chen et al.~\cite[Theorem 5]{ChenPrisms}. Degree layers allow unbounded maximum degree. Serraj's preprint~\cite{Serraj} on ordinary prime labelings of grids uses Hall estimates and predates~\cite{ChenPrisms} (4 and 20 December 2026, respectively). See also~\cite{HPT,Ho}.

Sections~\ref{prelim}--\ref{labeling} give the construction and reduce Theorems~\ref{general} and~\ref{apex} to the rank inequalities of Sections~\ref{large}--\ref{finite}. Sections~\ref{feedback}--\ref{families-sec} treat feedback vertices, cycle rank and graph families. Section~\ref{verification} lists the programs.

\section{Preliminaries}\label{prelim}

\subsection{Degree excess}
\begin{lemma}\label{excess}
Let $H$ be bipartite with bipartition $(A,B)$, $|A|\ge|B|=h$, with $m$ edges, $c$ components, cycle rank $r$, $N_+$ nonisolated vertices and $i_A$ isolated vertices in $A$.
\begin{enumerate}[label=\textup{(\alph*)}]
\item $E(H)=m-|A|+i_A=h+r-c+i_A$.
\item If $m>0$ then $E(H)\le h+r-1$.
\item If $H$ is a forest and $h>0$ then $E(H)\le h-1$.
\item If $A$ contains a larger colour class of every component, then $E(H)\le m-N_+/2$.
\end{enumerate}
\end{lemma}
\begin{proof}
(a) Every vertex of $A$ of positive degree contributes $d(v)-1$, and $\sum_{v\in A}d(v)=m$, so $E(H)=m-(|A|-i_A)$. Substitute $m=r+|A|+h-c$, since $H$ has $|A|+h$ vertices. (b) Some component has an edge, so $c\ge i_A+1$. (c) Here $r=0$, and a component meeting $B$ is not an isolated vertex of $A$, so again $c\ge i_A+1$. (d) The nonisolated vertices of $A$ number at least $N_+/2$.
\end{proof}

Part (b) and $h\le\lfloor n/2\rfloor$ give the last two assertions of Theorem~\ref{general}.

\subsection{Universal labels}
A label is \emph{universal} if it is coprime to every other label in $\{1,3,\dots,N\}$.

\begin{lemma}\label{universal}
Let $n\ge5$. The universal labels are $1$ and the primes $p$ with $N/3<p\le N$; there are exactly $P$ of them. In an odd prime labeling every vertex adjacent to all other vertices carries a universal label.
\end{lemma}
\begin{proof}
A prime $p$ with $3p>N$ has no other odd multiple up to $N$. A prime $p$ with $3p\le N$ shares $p$ with the label $3p$, and a composite label shares its least prime factor $q$ with the label $q$. Since $N\ge9$, the interval $(N/3,N]$ contains neither $2$ nor $3$, so $P$ counts exactly $1$ and the odd primes in it. The last assertion is immediate.
\end{proof}

\subsection{Splits and weights}
\begin{definition}
In the \emph{general split} $\G$ let $F$ be the set of odd labels divisible by $3$ or $5$; in the \emph{sparse split} $\Ss$ let $F$ be the set of odd labels divisible by $3$. Write $F=\{g_1<g_2<\cdots<g_f\}$, $f=|F|$, and extend the sequence $(g_i)$ indefinitely by the same rule. Let $\OO$ be the set of the remaining labels. For $y\in\OO$ put
\[
w(y)=\sum_{p\mid y}\frac1p
\]
over the distinct primes dividing $y$ (so $p\ge7$ in $\G$ and $p\ge5$ in $\Ss$), and list $\OO$ as $y_1,y_2,\dots$ by increasing weight, breaking ties by decreasing value. Let $C_m(v)$ be the number of labels of weight below $v$ in $\OO$ at order $m$, in the same split.
\end{definition}

\begin{lemma}\label{order}
\begin{enumerate}[label=\textup{(\alph*)}]
\item Labels of equal weight have the same prime divisors.
\item For $n\ge8$ in $\G$ and $n\ge5$ in $\Ss$, the universal labels are exactly the labels of $\OO$ of weight below $3/N$; hence they are $y_1,\dots,y_P$.
\end{enumerate}
\end{lemma}
\begin{proof}
(a) The reduced denominator of $\sum_{p\in S}1/p$ is $\prod_{p\in S}p$. (b) A universal prime exceeds $N/3\ge5$ (respectively $\ge3$), so it lies in $\OO$, and its weight is below $3/N$. Every other label of $\OO$ is a prime $p\le N/3$, of weight at least $3/N$, or composite with a prime factor at most $\sqrt N$, of weight at least $1/\sqrt N\ge3/N$.
\end{proof}

We also need the counting function $C(v)$ of positive integers up to $v$ coprime to $30$ in $\G$, or to $6$ in $\Ss$. Counting residues gives
\begin{equation}\label{C}
|C(v)-\beta v/2|\le1,\qquad \beta=8/15\text{ in }\G,\quad \beta=2/3\text{ in }\Ss.
\end{equation}

\begin{lemma}\label{prefix}
In $\G$, $|f-7n/15|\le2/3$, $f\le\lceil n/2\rceil$, $(5/2)i\le g_i\le30i/7$ and $g_i\ge30(i-1)/7$. In $\Ss$, $g_i=6i-3$ and $|f-n/3|\le1/3$. Among the first $s$ terms $g_1,\dots,g_s$, the number divisible by a prime $p$ is at most $12s/(7p)$ in $\G$ (for $p\ge7$) and at most $2s/(p+1)$ in $\Ss$ (for $p\ge5$).
\end{lemma}
\begin{proof}
In $\G$ the terms modulo $30$ are $3,5,9,15,21,25,27$ and $g_{i+7}=g_i+30$. The bounds on $g_i$ hold for $i\le7$ and are preserved by this step; the bounds on $f$ are checked for $n\le15$ and each further period adds $7$ to $f$ and at least $7$ to $\lceil n/2\rceil$. Since $p\nmid30$ in $\G$ and $p\nmid6$ in $\Ss$, the $j$-th term divisible by $p$ is $pg_j$. In $\G$, if $g_1,\dots,g_s$ contain $j>0$ multiples of $p$, then $(5/2)pj\le pg_j\le g_s\le30s/7$. In $\Ss$ the $j$-th multiple $3p(2j-1)$ has index $(p(2j-1)+1)/2\ge j(p+1)/2$.
\end{proof}

\section{The labeling and the reduction to rank inequalities}\label{labeling}

Throughout this section $G$, $U$, $t=|U|$, $H=G-U$, $(A,B)$ and $h=|B|$ are as in Theorem~\ref{apex}, $E=E(H)$, and a split is fixed. The standard labeling constructed in Subsection~\ref{construction} requires
\begin{equation}\label{fit}
t\le P\qquad\text{and}\qquad f\le|A|.
\end{equation}
Condition~\eqref{fit} is a hypothesis of this labeling, not of the whole section. It is assumed in Subsections~\ref{construction}--\ref{exclusion}, where the labeling is constructed and analysed, and in Lemma~\ref{tinylemma}. Proposition~\ref{rank} derives it from its own hypotheses, which Lemma~\ref{lastpositions} assumes. Lemma~\ref{cuts} and the direct argument for $n\le6$ in Subsection~\ref{assembly} do not use the standard labeling, and they cover configurations in which~\eqref{fit} fails. Since $|A|+h+t=n=f+|\OO|$, the second condition is equivalent to $t+h\le|\OO|$.

\subsection{The construction}\label{construction}
\begin{enumerate}[label=(\arabic*)]
\item Give $y_1,\dots,y_t$ to the vertices of $U$.
\item Reserve $y_{t+1},\dots,y_{t+h}$ for $B$.
\item Order $A$ as $v_1,v_2,\dots$ by nonincreasing degree in $H$. Give $g_1,\dots,g_f$ to $v_1,\dots,v_f$ and the unreserved labels $y_i$, $i>t+h$, to the remaining vertices of $A$ in any order.
\item Place $y_{t+h},y_{t+h-1},\dots,y_{t+1}$ on $B$ in this order, each on a vacant vertex none of whose neighbours in $A$ carries a label sharing a factor with it.
\end{enumerate}
We call a label \emph{conflicting} with $y$ if it shares a prime factor with $y$, and for $y\in\OO$ we put
\[
D(y)=\sum_{v\in A,\ \gcd(\ell(v),y)>1}d(v).
\]

\begin{lemma}\label{greedy}
Suppose the labels of $U$ are universal. If $D(y_{t+k})<k$ for $1\le k\le h$, step~(4) never gets stuck and yields an odd prime labeling. More generally, the labels $y_{t+1},\dots,y_{t+j}$ can be placed on any $j$ vacant vertices if Hall's condition holds for their allowed vertices.
\end{lemma}
\begin{proof}
Edges at $U$ are coprime because the labels there are universal, and $A$ and $B$ are independent in $H$. When $y_{t+k}$ is placed, $k$ vertices of $B$ are vacant, and a vacant vertex is excluded only if it is adjacent to a vertex of $A$ with a conflicting label; there are at most $D(y_{t+k})$ such vertices.
\end{proof}

\subsection{Degree layers}
For a label $y$ let $J_s=J_s(y)$ be the number of $i\le s$ such that $\ell(v_i)$ conflicts with $y$. Put $a_j=\#\{v\in A:d(v)>j\}$ for $j\ge0$, so $a_0$ is the number of nonisolated vertices of $A$.

\begin{lemma}\label{layers}
$D(y)=\sum_{j\ge0}J_{a_j}(y)$ and $\sum_{j\ge1}a_j=E$. At most $E/(f+1)$ indices $j\ge1$ satisfy $a_j>f$.
\end{lemma}
\begin{proof}
Since degrees do not increase along $v_1,v_2,\dots$, the first $a_j$ vertices are exactly those of degree greater than $j$. Thus $v_i$ lies in exactly $d(v_i)$ of these prefixes, namely those with $j<d(v_i)$, and summing over conflicting vertices gives the first identity. Summing $a_j$ over $j\ge1$ counts every vertex $(d(v)-1)_+$ times. The $a_j$ decrease, and each index $j\ge1$ with $a_j>f$ contributes at least $f+1$ to $E$.
\end{proof}

\subsection{Exclusion bounds}\label{exclusion}
In both bounds $y=y_{t+k}$ is a reserved label, $w=w(y)>0$ and $d=\omega(y)$ is its number of prime divisors. For each $p\mid y$ the odd multiples of $p$ up to $N$ number
\begin{equation}\label{mp}
m_p=\lfloor(N/p+1)/2\rfloor,\qquad m_p-\tfrac12<\frac np<m_p+\tfrac12,
\end{equation}
where the upper bound holds because $(2m_p+1)p$ is odd and exceeds $N$, hence is at least $2n+1$. Since $y$ is one of these multiples and is not on $A$,
\begin{equation}\label{Ja}
J_{|A|}(y)\le\sum_{p\mid y}(m_p-1)<nw-d/2 .
\end{equation}

\begin{lemma}[Sparse split]\label{sparse}
In $\Ss$, if $E\le n/2$ and $0<w<1/4$, then
\begin{equation}\label{forestcost}
D(y)<nQ(w)-w(n-2E),\qquad Q(w)=\frac{w(7-4w)}3 .
\end{equation}
\end{lemma}
\begin{proof}
Put $\lambda=2w\le1/2$. By Lemma~\ref{prefix}, $J_s\le\sum_{p\mid y}2s/(p+1)\le\lambda s$ for $0\le s\le f$. The multiples of $p$ in $F$ are the odd multiples of $3p$, at most $N/(6p)+1/2<n/(3p)+1/2$ of them, so $J_f\le nw/3+d/2$. For $s>f$ we have $J_s\le\min(J_{|A|},J_f+s-f)\le(1-\lambda)J_{|A|}+\lambda(J_f+s-f)$, hence, with $f\ge n/3-1/3$ and~\eqref{Ja},
\[
J_s-\lambda s\le(1-\lambda)J_{|A|}+\lambda(J_f-f)<\Delta:=\frac{nw(1-4w)}3+\Bigl(\lambda-\frac12\Bigr)d+\frac\lambda3 .
\]
Since $E\le n/2<2(f+1)$, at most one index $j\ge1$ has $a_j>f$ (Lemma~\ref{layers}). Each layer $a_j$ with $j\ge1$ contributes at most $\lambda a_j$, plus $\Delta_+$ for the possible long one, and the layer $a_0$ contributes at most $J_{|A|}$. Therefore $D(y)<nw-d/2+\lambda E+\Delta_+$. If $\Delta\ge0$, this equals
\[
nQ(w)-w(n-2E)+\bigl((2w-1)d+2w/3\bigr),
\]
and $(2w-1)d+2w/3\le8w/3-1<0$. If $\Delta<0$, then $D(y)<nw+2wE\le nQ(w)-w(n-2E)$, since $(4/3)(1-w)\ge1$.
\end{proof}

In $\G$ we use the cofactor inequality
\begin{equation}\label{cofactor}
C_m(v)+\tfrac12\ge\tfrac3{14}\bigl(m+\tfrac12\bigr)\qquad(v=0.027,\ m\ge31;\ \ v=0.079,\ m\ge1),
\end{equation}
which is part of Proposition~\ref{rank} below, and the rank function
\[
R(w)=\max\bigl\{5w/2,\ \min(25w/8,\ 0.052+5w/2,\ 0.477)\bigr\}.
\]

\begin{lemma}[General split]\label{generalbound}
In $\G$, if $w>0$, $n\ge217$, $E\le n$ and \eqref{cofactor} holds for all $m$, then $D(y)<nR(w)$.
\end{lemma}
\begin{proof}
Put $\lambda=12w/7$. By Lemma~\ref{prefix}, $J_s\le\lambda s$ for $s\le f$. If $p\mid y$ and $pg_i\le N$, then $g_i\ge30(i-1)/7$ forces $i<7n/(15p)+1$; hence $J_f\le(7/15)nw+d$.

\emph{Light labels, $w<0.17$.} Then $\lambda<0.2915$. For $s>f$, as in Lemma~\ref{sparse}, using $f\ge7n/15-2/3$, $d\ge1$ and $-1/2+(3/2+2/3)\lambda<3/20$,
\[
J_s-\lambda s\le(1-\lambda)J_{|A|}+\lambda(J_f-f)<nw\Bigl(\frac15-\frac{32w}{35}\Bigr)+\Bigl(-\frac12+\frac{3\lambda}2\Bigr)d+\frac{2\lambda}3\le\Delta_\G:=nw\Bigl(\frac15-\frac{32w}{35}\Bigr)+\frac{3d}{20},
\]
and $\Delta_\G>0$. Since $3(f+1)\ge7n/5+1>n\ge E$, at most two indices $j\ge1$ have $a_j>f$. Hence
\[
D(y)<nw-\frac d2+\lambda n+2\Delta_\G=\frac{nw(109-64w)}{35}-\frac d5 .
\]
The quadratic $w(109-64w)/35$ is at most $25w/8$, exceeds $5w/2$ by at most $(109/35-5/2)^2/(4\cdot64/35)<0.052$, and increases on $[0,0.17]$ to a value below $0.477$; so it is at most $R(w)$.

\emph{Heavy labels, $w\ge0.17$.} Fix $p\mid y$, and put $v=0.027$ if $p=7$ (then $m_7\ge31$ since $n\ge217$) and $v=0.079$ if $p\ge11$. The odd multiples of $p$ up to $N$ have cofactors $1,3,\dots,2m_p-1$. Each $z$ counted by $C_{m_p}(v)$ gives a label $pz\le N$ in $\OO$ of weight at most $1/p+w(z)<1/p+v<0.17\le w$; for fixed $p$ these labels are distinct and lighter than $y$, so they are among $y_1,\dots,y_{t+k-1}$ and none of them, nor $y$ itself, lies on $A$. Thus at most $m_p-C_{m_p}(v)-1$ multiples of $p$ lie on $A$, and by~\eqref{cofactor} and~\eqref{mp} this is at most $m_p-\frac12-\frac3{14}(m_p+\frac12)<\frac{11n}{14p}$. Counting a conflict more than once only increases the bound, so summing over $p$ gives $J_{|A|}<11nw/14$. As $\lambda(f+1)>(4/5)nw>J_{|A|}$, we get $J_s\le\lambda s$ for every $s$, and Lemma~\ref{layers} yields $D(y)<11nw/14+\lambda E\le5nw/2\le nR(w)$.
\end{proof}

\subsection{The rank inequalities}
Put $T_\G(n)=\max\{3,\lfloor n/200\rfloor,T_0(n)\}$, where $T_0(n)$ is $40,20,10,4$ for $n\ge3562,1072,516,219$, respectively, and $0$ for smaller $n$.

\begin{proposition}\label{rank}
Let $n\ge217$ and assume one of the following: in $\G$, $t\le T_\G(n)$ if $n\le n_*$ and $t\le\min\{0.00119n,P-1\}$ if $n>n_*$; in $\Ss$, $n>n_*$ and $t\le P-1$. Then $t<P$ and $f\le(n-t)/2$. For every $k$ with $1\le k\le\lfloor(n-t)/2\rfloor$ such that $y_{t+k}$ is not universal, and $k\ge5$ when $n>n_*$,
\begin{equation}\label{goal}
\G:\ \ nR(w(y_{t+k}))<k,\qquad\qquad \Ss:\ \ w(y_{t+k})<1/4\ \text{ and }\ nQ(w(y_{t+k}))<k.
\end{equation}
For $n>n_*$ moreover $w(y_{t+4})<8/(5n)$ in $\G$ and $w(y_{t+4})<5/(3n)$ in $\Ss$. Finally~\eqref{cofactor} holds for every $m\ge1$.
\end{proposition}

Section~\ref{large} proves Proposition~\ref{rank} for $n>n_*$ and Section~\ref{finite} for $217\le n\le n_*$, together with~\eqref{cofactor} for $m\le n_*$.

\subsection{\texorpdfstring{The last positions above $n_*$}{The last positions above n*}}
\begin{lemma}\label{lastpositions}
Let $n>n_*$ and assume the hypotheses of Proposition~\ref{rank}, with $E\le n$ in $\G$ and $E\le n/2$ in $\Ss$. Put $\kappa=4$ in $\G$ and $\kappa=3$ in $\Ss$, and suppose that $t\le P-\kappa+1$ or that $H$ has no four-cycle. Once the labels $y_{t+k}$ with $k\ge5$ are placed, the remaining reserved labels can be placed.
\end{lemma}
\begin{proof}
By Proposition~\ref{rank} each $y_{t+i}$ with $i\le4$ has weight below $8/(5n)$ (respectively $5/(3n)$), so it is $1$ or a prime $p>5n/8$ (respectively $p>3n/5$). If such a prime is not universal, its only conflicting label is $3p$, since $5p>N$. This label lies in $F$ at a position $i_p$ with $i_p\ge7p/10>7n/16$ in $\G$ by Lemma~\ref{prefix}, and $i_p=(p+1)/2>3n/10$ in $\Ss$. All of $v_1,\dots,v_{i_p}$ have degree at least $d_p=d(v_{i_p})$, so $i_p(d_p-1)\le E$, which gives $d_p\le3$ in $\G$ and $d_p\le2$ in $\Ss$. Thus each of these restricted labels is excluded from at most $\kappa-1$ vertices, and distinct restricted labels conflict with distinct vertices $v_{i_p}$.

Let $j=\min\{h,4\}$, so that the labels $y_{t+1},\dots,y_{t+j}$ remain for $j$ vacancies; if $j=0$ there is nothing to place.
\begin{enumerate}[label=(\alph*),leftmargin=*]
\item $t\le P-\kappa+1$ and $j<\kappa$. Then $t+j\le P$, so every remaining label is universal.
\item $t\le P-\kappa+1$ and $j\ge\kappa$. In $\Ss$ with $j=4$, first place $y_{t+4}$ greedily, using its at most $2$ exclusions among $4$ vacancies. Of the last $\kappa$ labels the first $\kappa-1$ are universal, so place $y_{t+\kappa}$ on one of the $\kappa$ vacancies and the universal labels on the rest.
\item Otherwise $H$ has no four-cycle and $t\le P-1$, so $y_{t+1}$ is universal. If $j<\kappa$, then $j=h\le3$. A vertex of $A$ with two neighbours in $B$ can be given a pair of them, and distinct vertices get distinct pairs because $H$ has no four-cycle, so at most $\binom h2<i_p$ vertices of $A$ have degree at least two. Hence every conflicting vertex $v_{i_p}$ has degree at most one; place the restricted labels first, each with at least one choice since at least two vacancies remain at its turn, and $y_{t+1}$ last. If $j\ge\kappa$, in $\Ss$ with $j=4$ first place $y_{t+4}$ greedily as in (b), and consider the last $\kappa$ labels on the last $\kappa$ vacancies. Each restricted label has an allowed vacancy. Two restricted labels conflict with distinct vertices of $A$, which have at most one common neighbour, so together they are allowed on at least $\kappa-1$ vacancies. At most $\kappa-1$ labels are restricted, and any set containing $y_{t+1}$ is allowed everywhere. This is Hall's condition, and Lemma~\ref{greedy} applies.
\end{enumerate}
\end{proof}

\subsection{Small orders}
\begin{lemma}\label{tinylemma}
Let $H=G-U$ have bipartition $(A,B)$ with $|A|\ge |B|$ and $E(H)\le n$. For $7\le n\le216$, use $\G$ and assume~\eqref{fit}. For $y=y_j$ with $t<j\le t+h$ let $I_s(y)$, $0\le s\le n-j$, count the labels conflicting with $y$ among the first $s$ terms of the sequence $g_1,\dots,g_f,y_{j+1},y_{j+2},\dots$, in which the labels $y_i$, $i>j$, are rearranged so that those conflicting with $y$ come first. If
\begin{equation}\label{tinyineq}
nI_s(y)<s\bigl(j-t-I_{n-j}(y)\bigr)\qquad(1\le s\le n-j),
\end{equation}
then $D(y_j)<j-t$.
\end{lemma}
\begin{proof}
The labels on $A$ are $g_1,\dots,g_f$ followed by some of the $y_i$ with $i>t+h\ge j$, and $|A|\le n-j$; hence $J_s(y)\le I_s(y)$ for every $s\le|A|$. By Lemma~\ref{layers}, $D(y)\le I_{n-j}+\sum_{i\ge1}a_i\max_sI_s/s\le I_{n-j}+n\max_sI_s/s<j-t$.
\end{proof}

The program \texttt{tiny.py} checks~\eqref{tinyineq} with exact integer arithmetic for every $2\le n\le216$, every $t\le3$ (with $t=3$ only for $n\ge49$, and omitting $t=1$ at $n=3,5$ and $t=2$ at $n\le6$), and every $j$ with $t<j\le\min\{|\OO|,\lfloor(n+t)/2\rfloor\}$. That is $45\,494$ triples. It also checks that $y_1,\dots,y_t$ are universal, and that $f\le n-t-h$ for all $h\le\lfloor(n-t)/2\rfloor$ except for the four balanced cuts below.

\begin{lemma}\label{cuts}
Let $t=2$, $n\in\{8,14,18,20\}$ and let $H=G-U$ have bipartition $(A,B)$ with $|A|=|B|=q=(n-2)/2$ and $E(H)\le n$. Then $G$ is odd prime, unless $n=8$, $H=K_{3,3}$ and every vertex of $U$ is adjacent to every vertex of $H$; in that case $G$ is not odd prime.
\end{lemma}
\begin{proof}
Give $U$ the label $1$ and the largest prime up to $N$, give one class of $H$ the labels in the column ``class'' below, and give the other class the remaining labels. The only pairs that then share a factor across the two classes are those listed.
\[
\begin{array}{c|l|l}
n&\text{class}&\text{conflicting pairs}\\\hline
8&3,9,15&15\text{--}5\\
14&3,7,9,15,21,27&15\text{--}5,\ 15\text{--}25\\
18&3,7,9,11,15,21,27,33&15\text{--}5,\ 15\text{--}25,\ 15\text{--}35,\ 35\text{--}7,\ 35\text{--}21\\
20&3,9,11,13,15,21,27,33,39&15\text{--}5,\ 15\text{--}25,\ 15\text{--}35,\ 21\text{--}7,\ 21\text{--}35
\end{array}
\]
So it suffices to realize every listed pair on a non-adjacent cross pair. Let $\overline H$ be the bipartite complement of $H$ (the cross pairs that are not edges). Since $|A|=|B|$, either class may receive the listed labels. Since $m(H)\le E+|A|\le n+q$, $\overline H$ has at least $q^2-q-n$ edges.

At $n=8$ any edge of $\overline H$ carries $15$--$5$. If $H=K_{3,3}$ but some vertex $u\in U$ is non-adjacent to some $x\in H$, put $15$ at $x$, $5$ at $u$, $1$ at the other vertex of $U$, and $3,9$ on the class of $x$; the remaining labels $7,11,13$ are universal. If $H=K_{3,3}$ and all edges between $U$ and $H$ are present, the labels $3,9,15$ need an independent set of size three, which is a class of $K_{3,3}$; then $5$ must avoid all neighbours of the vertex labeled $15$, but its only non-neighbours lie in its own class, which is full.

At $n=14$, $\overline H$ has at least $16$ edges, so it contains a vertex with two neighbours; put $15$ there and $5,25$ at the two neighbours. At $n=18$ and $n=20$, $\overline H$ has more than $4q$ edges on $2q$ vertices. Deleting vertices of degree at most two keeps the number of edges more than twice the number of vertices, so it ends in a nonempty subgraph of minimum degree at least three and average degree greater than four. Choose there $x$ of degree at least five and a neighbour $y$ of $x$. At $18$ put $15$ at $x$ and $35$ at $y$, then $5,25$ at two further neighbours of $x$ and $7,21$ at two further neighbours of $y$. At $20$ put $15$ at $x$, $35$ at $y$, $21$ at a neighbour $z\ne x$ of $y$, $7$ at a neighbour of $z$ other than $y$, and $5,25$ at two neighbours of $x$ other than $y$ and the vertex labeled $7$.
\end{proof}

\subsection{\texorpdfstring{Proof of Theorems~\ref{general} and~\ref{apex}}{Proof of Theorems 1.2 and 1.3}}\label{assembly}
Theorem~\ref{general} is the case $t=0$ of Theorem~\ref{apex}. We distinguish four ranges of $n$.
\begin{enumerate}[label=(\alph*),leftmargin=*]
\item $n\le6$. We argue directly, without the standard labeling. Only $3$ and $9$ can share a factor. When $9$ is a label, $n\ge5$ and $H$ has at least three vertices, hence two non-adjacent ones, which receive $3$ and $9$.
\item $7\le n\le216$. Here $t\le2$, or $t=3$ and $n\ge49$. If $f\le|A|$, use $\G$. By \texttt{tiny.py} the labels of $U$ are universal, so $t\le P$ and~\eqref{fit} holds, and by Lemma~\ref{tinylemma} $D(y_j)<j-t$ for every reserved $y_j$, so Lemma~\ref{greedy} applies. If $f>|A|$, the hypotheses of Lemma~\ref{cuts} hold.
\item $217\le n\le n_*$. Use $\G$. Each of (i)--(iii) gives $t\le T_\G(n)$, so Proposition~\ref{rank} yields~\eqref{fit} and~\eqref{goal}. Lemma~\ref{generalbound} gives $D(y_{t+k})<nR(w)<k$ for non-universal reserved labels, universal labels have $D=0$, and Lemma~\ref{greedy} applies.
\item $n>n_*$. Use $\G$ if $t\le\min\{0.00119n,P-3\}$, or if $t\le\min\{0.00119n,P-1\}$ and $H$ has no four-cycle; this includes the cases (i) and (ii). Use $\Ss$ in the remaining cases of~(iv), where $E\le n/2$. Proposition~\ref{rank} yields~\eqref{fit}; with Lemma~\ref{generalbound}, respectively Lemma~\ref{sparse} (note $n-2E\ge0$), it handles the ranks $k\ge5$, and Lemma~\ref{lastpositions} handles $k\le4$.\qed
\end{enumerate}

\section{\texorpdfstring{Rank inequalities above $n_*$}{Rank inequalities above n*}}\label{large}
In this section $n>n_*$, $X=2n$, $L=\log X>19.8$ and $u=k/n$. For $u\le1/2$ put
\[
\theta_\G(u)=\begin{cases}8u/25,&u\le0.26,\\ 2(u-0.052)/5,&0.26<u\le0.477,\\ 2u/5,&u>0.477,\end{cases}\qquad \theta_\Ss(u)=Q^{-1}(u)\in[0,1/4].
\]
Then $nR(w)<k$ if and only if $w<\theta_\G(u)$, and ($w<1/4$ and $nQ(w)<k$) if and only if $w<\theta_\Ss(u)$. Consequently~\eqref{goal} for $y_{t+k}$ is equivalent to
\begin{equation}\label{count}
C_n(\theta(u))\ge t+k .
\end{equation}
Both $\theta_\G(u)\ge8u/25$ and $\theta_\Ss(u)\ge3u/7\ge8u/25$ hold for all $u\le1/2$, since $R(w)\le25w/8$ and $Q(w)\le7w/3$. We use the bounds (3.2), (3.5) and (3.6) of Rosser and Schoenfeld and their product bound (3.27), stated after their Theorem~7~\cite{RosserSchoenfeld}, with Euler's constant $\gamma$; (3.27) is used below at $z\ge100$:
\begin{gather}
 \pi(x)>\frac x{\log x}\ \ (x\ge17),\qquad \pi(x)<\frac{1.25506\,x}{\log x},\qquad \pi(x)<\Bigl(1+\frac{1.5}{\log x}\Bigr)\frac x{\log x}\ \ (x>1),\label{pi}\\
 \prod_{p\le z}\Bigl(1-\frac1p\Bigr)>\frac{e^{-\gamma}}{\log z}\Bigl(1-\frac1{\log^2 z}\Bigr)\quad(z>1).\label{prod}
\end{gather}
Partial summation, using $\pi(z)>z/\log z$ at the boundary and $\pi(v)\le1.25506v/\log z$ for $v\ge z$, gives for $z\ge100$
\begin{equation}\label{s2}
 \sum_{p>z}\frac1{p^2}=-\frac{\pi(z)}{z^2}+2\int_z^\infty\frac{\pi(v)}{v^3}\,dv\le\frac{1.51012}{z\log z}.
\end{equation}

For $a>0$ with $an>1$ write $L_a=L+\log(a/2)$ and $\ell=L-\log3$. By~\eqref{pi}, the number of primes in $(an,X]$ exceeds $c_1(a)n/L$ and the number of primes in $(an,X/3]$ exceeds $c_3(a)n/\ell$, where
\[
c_1(a)=2-a\Bigl(1+\frac{1.5}{L_a}\Bigr)\frac L{L_a},\qquad c_3(a)=\frac23-a\Bigl(1+\frac{1.5}{L_a}\Bigr)\frac{\ell}{L_a}.
\]
We use $c_1$ with $a\in\{2/3,1/32\}$ and $c_3$ with $a\in\{3/5,5/8,1/32\}$, always with $an>10^6$. For these values both increase with $L$, because $1+1.5/L_a$ and $L/L_a$ decrease, and $\ell/L_a$ decreases when $a<2/3$. At $L=19.8$ one has $c_1(2/3)>1.1$, $c_1(1/32)>1.94$, $c_3(3/5)>0.01$ and $c_3(1/32)>0.625$, and at $L=25$ one has $c_3(5/8)>0.0005$.

\begin{lemma}\label{few}
Let $n>n_*$.
\begin{enumerate}[label=\textup{(\alph*)}]
\item $1.1n/L<P-1<(4/3+2.28/L)n/L<0.074n$, and $P-1<1.425n/L\le0.057n$ if $L\ge25$.
\end{enumerate}
Under the hypotheses of Proposition~\ref{rank} moreover:
\begin{enumerate}[label=\textup{(\alph*)},resume]
\item at least $t+99$ labels have weight below $8/(5n)$ in $\G$, respectively below $5/(3n)$ in $\Ss$;
\item \eqref{goal} holds for $5\le k\le n/40$.
\end{enumerate}
\end{lemma}
\begin{proof}
(a) As $X$ is even, $P-1=\pi(X)-\pi(X/3)$, the number of primes in $(2n/3,X]$, which exceeds $c_1(2/3)n/L$. For the upper bound, \eqref{pi} gives $P-1<(1+1.5/L)X/L-(X/3)/\ell=(2+3/L-2L/(3\ell))n/L$, and $2L/(3\ell)\ge2/3+(2\log3)/(3L)$ gives $2+3/L-2L/(3\ell)<4/3+2.28/L$; the numerical bounds follow at $L=19.8$ and $L=25$.

(b) In $\G$ with $L<25$ we have $t\le0.00119n<1.1n/25-99<P-99$, so $y_1,\dots,y_{t+99}$ are universal, of weight below $3/N<8/(5n)$. In the remaining cases ($\Ss$, or $\G$ with $L\ge25$) we have $t\le P-1$. The labels of weight below $8/(5n)$ include $1$, the $P-1$ universal primes and the primes in $(5n/8,X/3]$, which number more than $c_3(5/8)n/\ell>98$ when $L\ge25$. In $\Ss$ the primes in $(3n/5,X/3]$, more than $c_3(3/5)n/\ell>98$, have weight below $5/(3n)$.

(c) For $5\le k\le99$: in $\G$, $\theta_\G(u)\ge8k/(25n)\ge8/(5n)$, so~(b) gives~\eqref{count}. In $\Ss$, $y_{t+k}$ has weight below $5/(3n)$, so $nQ(w)<(7/3)(5/3)<4<k$. For $k\ge100$ we have $8u/25\ge32/n$, and the labels of weight below $32/n$ include $1$ and the primes in $(n/32,X]$. In $\G$ with $L<25$ these number more than $c_1(1/32)n/L>0.0776n>t+n/40$. Otherwise they number more than $(P-1)+c_3(1/32)n/\ell\ge t+0.625n/L$. This proves~\eqref{count} for $100\le k\le n/40$ in the first case and for $100\le k\le0.625n/L$ in the second.

There remains $L>25$ and $0.625/L<u\le1/40$. Put $z=2.5/u$, so that $100\le z<\varrho L$ with $\varrho=125/31$. By inclusion--exclusion and~\eqref{prod}, more than
\[
X\prod_{p\le z}\Bigl(1-\frac1p\Bigr)-2^{\pi(z)}>\frac{1.06n}{\log z}-X^{0.77}
\]
integers up to $X$ have no prime factor at most $z$, since $2e^{-\gamma}(1-1/\log^2100)>1.06$ and, by~\eqref{pi}, $\pi(z)\log2<1.25506\,\varrho L\log2/\log(\varrho L)\le0.77L$ for $L\ge25$. These integers are labels in $\OO$. If such an integer is divisible by a prime $p>z$, its cofactor up to $X/p$ avoids all primes up to $31$; by~\eqref{C} for $\G$ and inclusion--exclusion over the eight primes from $7$ to $31$ there are at most $0.306n/p+256$ such cofactors, since $(8/15)\prod_{7\le q\le31}(1-1/q)<0.306$. By Markov's inequality, \eqref{s2} and $\sum_{2\le j\le X}1/j\le L$, at most
\[
\frac{25}{8u}\sum_{z<p\le X}\frac1p\Bigl(\frac{0.306n}p+256\Bigr)<\frac{0.58n}{\log z}+1300L^2
\]
of them have weight at least $8u/25$. Finally $X^{0.77}+1300L^2=n(2e^{-0.23L}+2600L^2e^{-L})<0.031n/\log z$, because $(2e^{-0.23L}+2600L^2e^{-L})\log(\varrho L)<0.031$ for $L\ge25$. Moreover $(u+t/n)\log z\le(\log100)/40+1.425\log(\varrho L)/L<0.38$, where both bounds decrease for $L\ge25$. Hence more than $(1.06-0.58-0.031)n/\log z>0.38n/\log z>t+k$ labels have weight below $8u/25\le\theta(u)$.
\end{proof}

Let $\HH$ be the set of the $l$ primes from $7$ to $31$ in $\G$ ($l=8$), or from $5$ to $31$ in $\Ss$ ($l=9$). For $S\subseteq\HH$ put
\[
 w_S=\sum_{p\in S}\frac1p,\quad
 d_S=\beta\prod_{p\in S}\frac1p\prod_{p\in\HH\setminus S}\Bigl(1-\frac1p\Bigr),
 \quad E_S=2^{l-|S|},\quad \delta_S=E_S/n_* .
\]
A label has \emph{pattern} $S$ if its prime divisors in $\HH$ are exactly the elements of $S$; for such a label put $T(y)=w(y)-w_S$, the contribution of its prime divisors above $31$. Let $\tau=0.00621$.

\begin{lemma}\label{moment}
At least $n(d_S-\delta_S)$ labels of $\OO$ have pattern $S$. Over them $\sum T(y)\le nM_S$ and $\sum T(y)^2\le nV_S$, where $M_S=d_S\tau+2.3\delta_S$ and $V_S=d_S(\tau^2+10^{-4})+5.3\delta_S$.
\end{lemma}
\begin{proof}
Let $A_S(v)$ count the integers up to $v$ coprime to $30$ (respectively $6$) with pattern $S$, and $P_S=\prod_{p\in S}p$. By inclusion--exclusion and~\eqref{C},
\[
 A_S(v)=\sum_{W\subseteq\HH\setminus S}(-1)^{|W|}C\Bigl(\frac{v}{P_SP_W}\Bigr),\qquad |A_S(v)-vd_S/2|\le E_S .
\]
With $v=X$ the count is at least $nd_S-E_S\ge n(d_S-\delta_S)$. Let $q,q'$ denote primes in $(31,X]$. Dividing a label by such a prime preserves both its pattern and its coprimality to $30$ (respectively $6$). Hence $\sum T(y)=\sum_qA_S(X/q)/q$ and
\[
\sum T(y)^2=\sum_q\frac{A_S(X/q)}{q^2}+\sum_{q\ne q'}\frac{A_S(X/(qq'))}{qq'},
\]
where the second sum runs over ordered pairs and the diagonal term only requires $q\mid y$. Let $\sigma_j=\sum_qq^{-j}$. Summing $\lceil10^{16}/q^j\rceil$ over the primes $32\le q\le10^6$ and adding $10^{16}\cdot10^{6(1-j)}/(j-1)$ for the integers beyond $10^6$ shows that $10^{16}\sigma_2$ and $10^{16}\sigma_3$ are at most $61\,971\,620\,680\,491$ and $975\,751\,607\,656$, so $\sigma_2<\tau$ and $\sigma_3<10^{-4}$. Partial summation gives $\sigma_1\le\pi(X)/X+\int_{31}^X\pi(v)v^{-2}\,dv$, so~\eqref{pi} gives $\sigma_1\le g(L)=1.25506(1/L+\log(L/\log31))$. One has $g(L)<2.27$ at $X=2n_*$, and $0<2g'(L)<2\cdot1.25506/L<g(L)$ for $L\ge19.8$, so $g(L)^j/X$ decreases for $j=1,2$. Hence $\sigma_1\le2.3n/n_*$ and $\sigma_1^2\le5.3n/n_*$. Inserting $A_S(v)\le vd_S/2+E_S$ bounds the two moments by $nd_S\sigma_2+E_S\sigma_1\le nM_S$ and $nd_S(\sigma_3+\sigma_2^2)+E_S\sigma_1^2\le nV_S$, since $\sigma_2+\sum_{q\ne q'}(qq')^{-1}=\sigma_1^2$ and $\sum_{q\ne q'}(qq')^{-2}\le\sigma_2^2$.
\end{proof}

\begin{lemma}\label{many}
Let $n>n_*$. Then~\eqref{cofactor} holds for $m=n$. Under the hypotheses of Proposition~\ref{rank}, \eqref{goal} holds for the ranks $k$ in that proposition with $1/40\le u\le1/2$.
\end{lemma}
\begin{proof}
On a pattern $S$, a label of weight at least $v$ has $T(y)\ge v-w_S$. By Markov's and Chebyshev's inequalities applied to the two moments of Lemma~\ref{moment},
\[
 \frac{C_n(v)}n\ge B(v):=\sum_{S:\ w_S<v}
 \Bigl(d_S-\delta_S-\min\Bigl\{\frac{M_S}{v-w_S},\frac{V_S}{(v-w_S)^2}\Bigr\}\Bigr)_+ .
\]
Let $j/1000<u\le(j+1)/1000$ with $25\le j\le499$, the first cell including $u=1/40$. Put $v_j=\theta(j/1000+)$, the right limit, which is at most $\theta(u)$; in particular $u=0.477$ uses $j=476$ in $\G$. In $\Ss$, round $v_j$ down to a multiple of $10^{-6}$. With exact rational arithmetic, \texttt{head.py} verifies $B(0.027)>0.238$ in $\G$, so $C_n(v)>0.238n>3n/14$ for both $v$ in~\eqref{cofactor}, and
\[
 B(v_j)>\frac{j+1}{1000}+0.00119\ \text{ in }\G,\qquad
 B(v_j)>\min\Bigl\{\frac{j+75}{1000},1-\frac j{1000},0.537\Bigr\}\ \text{ in }\Ss .
\]
The least surpluses, at $j=499$ and $j=424$, exceed $3.005\cdot10^{-6}$ and $2.386\cdot10^{-3}$. In $\G$ the target is at least $u+t/n$, because $u\le(j+1)/1000$ and $t\le0.00119n$; equality can occur, and the strict inequality comes from $B(v_j)$. In $\Ss$ each of the three targets exceeds $(k+t)/n$: the first because $t<0.074n$, the second because $2k+t\le n$ and $u>j/1000$ (at $u=1/40$ use the third bound), and the third because $(k+t)/n\le1/2+t/(2n)<0.537$. Hence~\eqref{count} holds.
\end{proof}

\begin{proof}[Proof of Proposition~\ref{rank} for $n>n_*$]
The hypotheses give $t\le P-1$. In $\G$, $t\le0.00119n$ and $f\le7n/15+2/3$ give $f\le(n-t)/2$; in $\Ss$ this follows from $t<0.074n$ and $f\le n/3+1/3$. Inequality~\eqref{goal} for $5\le k\le n/40$ is Lemma~\ref{few}(c), and for $n/40\le k\le(n-t)/2$ it is Lemma~\ref{many}. The bound on $w(y_{t+4})$ is Lemma~\ref{few}(b). Inequality~\eqref{cofactor} holds for $m\le n_*$ by Section~\ref{finite} and for $m>n_*$ by Lemma~\ref{many}.
\end{proof}

\section{Finite orders}\label{finite}

\subsection{\texorpdfstring{Proposition~\ref{rank} for $217\le n\le n_*$}{The rank inequalities for 217 <= n <= n*}}\label{finiteblocks}
Cover $[217,n_*]$ by consecutive blocks $[n_1,n_2]$ with $n_2=\min\{n_*-1,n_1+\lfloor n_1/1000\rfloor\}$, followed by the single block $\{n_*\}$. For each block let $T=T_\G(n_2)$. Scale weights by $Z=10^{12}$: for each label $y\le2n_1-1$ of $\OO$ compute $\sum_{p\mid y}\lceil Z/p\rceil$, round it up to the grid $0=s^{(0)}<s^{(1)}<\cdots$ with $s^{(i+1)}=s^{(i)}+1+\lfloor s^{(i)}/8192\rfloor$, and sort the results as $s_1\le s_2\le\cdots$. The program \texttt{finite.cpp} verifies
\[
(2n_2-1)s_{T+1}<3Z\qquad\text{and}\qquad n_2R(s_j/Z)<\max\{2,j-T\}\quad(1\le j\le T+\lfloor(n_2-1)/2\rfloor),
\]
where it suffices to test the first rank in each grid cell. These checks imply Proposition~\ref{rank} on the block. Let $n\in[n_1,n_2]$ and $t\le T_\G(n)\le T$. At order $n$ there are at least as many labels as at order $n_1$, so $w(y_j)\le s_j/Z$ for every $j$. Hence $y_1,\dots,y_{T+1}$ have weight below $3/(2n_2-1)\le3/N$ and are universal by Lemma~\ref{order}; in particular $t<P$. For $j=t+k$ with $k\ge2$ and $j\le\lfloor(n+t)/2\rfloor\le T+\lfloor(n_2-1)/2\rfloor$, we get $nR(w(y_j))\le n_2R(s_j/Z)<\max\{2,j-T\}\le k$, and the rank $k=1$ is universal. The fit $f\le(n-t)/2$ follows from $t\le(n-20)/15$ and Lemma~\ref{prefix}. The same program checks $28C_m(v)+14\ge6m+3$ at every $m\le n_*$, counting, before binning, the labels whose rounded-up scaled weight lies below the scaled threshold of~\eqref{cofactor}; this gives a lower bound for $C_m(v)$. There are $12\,573$ blocks.

The program \texttt{exact.c} repeats the block check by a different method, on blocks of the same width whose last one is $[199\,876\,984,n_*]$ ($12\,572$ blocks). A segmented sieve gives exact weights $\mathrm{num}/\mathrm{rad}(y)$. The program compares them with $163\,189$ rational thresholds and records each block's least slack. It confirms the same shifts $T$, the universality of the first $T+1$ labels, and~\eqref{cofactor} for every $m\le n_*$.

\subsection{The forest range}
\begin{proposition}\label{forestrange}
Let $5\le n\le n_*$ and $t=P-1$. Let $H=G-U$ be a forest with a bipartition $(A,B)$, $|A|\ge|B|=h\ge1$. Then $G$ is odd prime.
\end{proposition}
\begin{proof}
Use $\Ss$ and give $U$ the universal labels $y_1,\dots,y_t$ (Lemma~\ref{order}). Put $M=n-t$ and $h_{\max}=\lfloor M/2\rfloor$. By Lemma~\ref{excess}(c), $E\le h-1<h_{\max}\le n/2$, and $H$ has no four-cycle.

\emph{Orders $601\le n\le n_*$.} We need $f\le M-h_{\max}$, so that $f\le|A|$, and $2f>h_{\max}$, so that at most one index $i\ge1$ has $a_i>f$. For $n\le50000$ the program \texttt{middle.cpp} checks both directly; for larger $n$ both follow from $|f-n/3|\le1/3$ (Lemma~\ref{prefix}) and $t\le T\le n_1/4$, which \texttt{blocks.cpp} checks. Both programs also verify that $w(y_{t+3})<5/(3n)$, so that $y_{t+3}$ is a prime above $3n/5$. As in Lemma~\ref{lastpositions}, each of $y_{t+1},y_{t+2},y_{t+3}$ is universal or excluded from at most two vacancies, since for the vertex of degree $d$ carrying $3p$ we have $i_p(d-1)\le E<n/2$ and $i_p=(p+1)/2>3n/10$, whence $d-1<5/3$ and $d\le2$. Since $y_{t+1}$ is universal and $H$ has no four-cycle, case~(c) of that proof, with $\kappa=3$, places the last $\min\{h,3\}$ labels; this includes $h=1,2$. For the ranks $k\ge4$ we bound $D(y_{t+k})$.

On $[50001,n_*]$ the program \texttt{blocks.cpp} uses blocks with $n_2=\min\{n_*,n_1+\lfloor n_1/2000\rfloor\}$, a grid with ratio about $1+1/4096$, $T=\pi(2n_2-1)-\pi((2n_1-1)/3)\ge t$, and scaled weights $x_j$, the grid values divided by $Z=10^{12}$ as in Section~\ref{finiteblocks}. It verifies $T\le n_1/4$, $x_{T+3}<5/(3n_2)$ and
\[
x_j<\tfrac14,\qquad n_2Q(x_j)-Tx_j<j-T\qquad(T+4\le j\le\lfloor(n_2+T)/2\rfloor),
\]
in $16\,553$ blocks. For $k\ge4$ and $t+k\le T+3$ this gives $nQ(w(y_{t+k}))<(7/3)(5/3)<4\le k$. For $j=t+k>T+3$, since $n_2Q'(x)-T\ge5n_2/3-T>0$ on $[0,1/4]$,
\[
nQ(w(y_j))+t(1-w(y_j))\le n_2Q(x_j)+T(1-x_j)<j .
\]
In both cases Lemma~\ref{sparse} with $n-2E\ge t$ gives $D(y_{t+k})<nQ(w)-wt\le k$.

On $[601,50000]$ the program \texttt{middle.cpp} works with exact counts at each order. For $y=y_j$ with $t+4\le j\le t+h_{\max}$, let $\rho=\min\{1,\sum_{p\mid y}2/(p+1)\}$. Let $c_F$ be the number of multiples of the primes of $y$ in $F$, summed over $p\mid y$, and $c_Y$ the corresponding number among the labels $y_i$, $i>j$. Then $J_s\le\rho s$ for $s\le f$ and $J_{f+x}\le c_F+\min(c_Y,x)$. If no index $i\ge1$ has $a_i>f$, then
\[
D\le c_F+\min(c_Y,M-h-f)+\rho h\le c_F+c_Y+\rho\min\{h_{\max},M-f-c_Y\},
\]
using $\min(c_Y,x)\le c_Y+\rho(x-c_Y)$ at $x=M-h-f$ for the second term of the minimum. If one index has $a_i=s'>f$, then
\[
D-2c_F\le\min(c_Y,M-h-f)+\min(c_Y,s'-f)+\rho(h-s')\le\min\{M-2f,\ 2c_Y+\rho(h_{\max}-f-c_Y)\}.
\]
Here the first bound replaces both minima by their second arguments and uses $\rho\le1$, $s'\le E<h$. The second bound uses $\min(c_Y,M-h-f)\le c_Y$ and $\min(c_Y,s'-f)\le c_Y+\rho(s'-f-c_Y)$. Scanning the labels from the heaviest, the program checks that both bounds are below $k=j-t$; it tests $545\,848\,638$ ranks.

\emph{Orders $5\le n\le600$.} Here \texttt{forest.cpp} uses a modified order on $A$. It moves the powers of three to the front of $F$ (stably) and appends $y_{|\OO|},y_{|\OO|-1},\dots,y_{t+1}$. For each $h\le h_{\max}$, $A$ receives the first $M-h$ terms in degree order and $B$ the last $h$. The program checks $f\le M-h_{\max}$. For each label $y$ on $B$ it computes
\[
\mathrm{cost}(y)=J_{M-h}(y)+\Bigl\lfloor(h-1)\max_{1\le s<h}\frac{J_s(y)}s\Bigr\rfloor,
\]
with an empty maximum read as zero. Since every layer $a_j$ with $j\ge1$ satisfies $a_j\le E\le h-1$, Lemma~\ref{layers} gives $D(y)\le\mathrm{cost}(y)$. Sort the labels of $B$ by cost, then by number of conflicts, then by last conflict position, and place them from the most expensive. The label with sorted index $i\ge0$ meets $i+1$ vacancies, so $\mathrm{cost}\le i$ suffices. One exception is allowed: costs at most $0$, $2$ and $2$ at the indices $0$, $1$ and $2$, where the labels with indices $1$ and $2$ each have a single conflicting vertex and these vertices differ. Then the last three labels are placed by Hall's condition, as in Lemma~\ref{lastpositions}. If the test fails, a single transposition of two labels is allowed, among $A$ and $B$ or within $A$, and the test is repeated with gcd conflicts. All $70\,831$ pairs $(n,h)$ pass, with $51$ transpositions; \texttt{witness.cpp} replays them from \texttt{swaps.dat}.
\end{proof}

\emph{An independent implementation.} Separate programs, written from this section with exact rational arithmetic, confirm the proposition on the whole range (Section~\ref{verification}). They reproduce the $70\,831$ pairs and $51$ failures of the cost test for $n\le600$ and find their own exchanges, and they test the middle bounds at every order $601\le n\le60\,000$. At every order $31\,124\le n\le60\,000$ the condition $nQ(w(y_{t+k}))-t\,w(y_{t+k})<k$ of Lemma~\ref{sparse} already holds for all $4\le k\le\lfloor(n-t)/2\rfloor$ without blocks.

On $[50\,001,n_*]$ the programs use blocks $[n_1,n_2]$ with $n_2=\min\{n_*,n_1+\lfloor n_1/1000\rfloor\}$, the largest value $T$ of $t$ on the block, the labels up to $2n_1-1$, and
\[
 \Phi(x)=n_2Q(x)+T(1-x),
\]
which increases on $[0,1/4]$ because $n_2Q'(x)\ge5n_2/3>T$ there. The $169\,409$ grid thresholds are $m/2^{44}$, starting at $m=8192$ and iterating $m\gets\min\{2^{42},m+\lfloor m/8192\rfloor\}$ until $m=2^{42}$. For $T+4\le j\le\lfloor(n_2+T)/2\rfloor$ let $g$ be the first threshold strictly above $w(y_j)$ at order $n_1$. Adding labels cannot increase the $j$th weight, so $w(y_j)<g$ throughout the block. At the first such rank in each occupied cell the programs verify $\Phi(g)\le j$ and $100(j-\Phi(g))>j-T$ exactly. Both inequalities strengthen as $j$ increases within the cell. For any order $n$ in the block put $k=j-t$ and $w=w(y_j)$. Since $n\le n_2$, $\Phi(w)<\Phi(g)$ and $1-w>3/4$,
\[
 k-nQ(w)+tw\ \ge\ j-\Phi(w)+(T-t)(1-w)\ >\ \frac{j-T}{100}+\frac{T-t}{100}\ =\ \frac k{100}.
\]
Thus the certified margin, measured against $j-T$, becomes a margin above $1\%$ of $k$ in the condition of Lemma~\ref{sparse}: replacing $T$ by $t$ adds $T-t$ to the denominator and at least $3(T-t)/4$ to the slack. For $t+4\le j\le T+3$ the weight is below $5/(3n)$, so $nQ(w)<35/9\le35k/36$ and the relative margin is at least $1/36$.

\section{The feedback vertex threshold}\label{feedback}
\begin{proof}[Proof of Theorem~\ref{sharpfeedback}]
\emph{Sharpness.} First, $n-P\ge2$: the number $P-1$ is at most the number of odd integers in $(N/3,N]$, so $n-P\ge(n-5)/3\ge2$ for $n\ge11$, and $n-P\in\{2,4\}$ for $5\le n\le10$. Let $G$ be the join of $K_P$ with a star on $n-P\ge2$ vertices. The $P$ clique vertices and the centre of the star are adjacent to all other vertices, so by Lemma~\ref{universal} they need $P+1$ universal labels; hence $G$ is not odd prime. Deleting the clique leaves a tree, and the clique together with the centre and one leaf forms $K_{P+2}$, which needs $P$ deletions. Thus $\phi(G)=P$.

\emph{Sufficiency.} Let $\phi(G)\le P-1$ and enlarge a minimum feedback vertex set to a set $U$ of exactly $t=P-1$ vertices. Then $H=G-U$ is a forest; put a larger colour class of each component into $A$. If $h=0$, $H$ has no edges and any labeling with universal labels on $U$ is odd prime. Otherwise $E\le h-1<n/2$ by Lemma~\ref{excess}(c), and $H$ has no four-cycle. For $n>n_*$ apply Theorem~\ref{apex}(iv); for $n\le n_*$ apply Proposition~\ref{forestrange}.
\end{proof}

\section{Cycle rank and independence}\label{cyclerank}

\begin{lemma}\label{fvbound}
Every graph of order $n$ with cycle rank $r$ and cycle packing number $\nu$ satisfies $\phi\le\min\{r,\lfloor(r+\nu)/2\rfloor,\lfloor(2r+n)/5\rfloor\}$.
\end{lemma}
\begin{proof}
The cycle space $\mathcal Z(G)$ over $\mathbb F_2$ has dimension $r$. As long as two distinct cycles $C_1,C_2$ share a vertex, choose a common vertex $v$ at which their edge pairs differ. Such a vertex exists, since otherwise following edges from a common vertex would give $C_1=C_2$. Restricting even subgraphs to the edges at $v$ is a linear map with kernel $\mathcal Z(G-v)$. The restrictions of $C_1$ and $C_2$ are distinct nonzero vectors, hence linearly independent, so $\dim\mathcal Z(G-v)\le\dim\mathcal Z(G)-2$. Delete $v$ and repeat. After $k$ deletions the remaining cycles are pairwise vertex-disjoint, say $l$ of them, and they form a basis of the remaining cycle space. Indeed, every even subgraph decomposes into cycles and the $l$ cycles have disjoint edge sets. Hence $2k+l\le r$, $k+3l\le n$ and $l\le\nu$. Deleting one vertex from each remaining cycle leaves a forest, so $\phi\le k+l$. Now $k+l\le r$, $2(k+l)\le r+\nu$ and $5(k+l)=2(2k+l)+(k+3l)\le2r+n$.
\end{proof}

\begin{proof}[Proof of Corollary~\ref{cycles}(a)]
Each condition gives $\phi\le P-1$ by Lemma~\ref{fvbound}; apply Theorem~\ref{sharpfeedback}.
\end{proof}

\subsection{The independence criterion}
Let $r\le11$ and $a=\lfloor(n+1)/3\rfloor$; necessity was shown in the introduction. Since $c\ge1$, $m=n+r-c\le n+10$.

\emph{Orders $n\ge1072$.} Let $U$ be a minimum feedback vertex set. Lemma~\ref{fvbound} gives $t=\phi\le11\le20$, and $E(G-U)\le h\le n$ by Lemma~\ref{excess}(c), so Theorem~\ref{apex}(ii) applies.

\emph{Orders $5\le n<1072$.} By Lemma~\ref{fvbound} with $\nu\le\lfloor n/3\rfloor$, Theorem~\ref{sharpfeedback} applies unless $P-1<\min\{11,\lfloor(22+n)/5\rfloor,\lfloor(11+\lfloor n/3\rfloor)/2\rfloor\}$. By direct prime counts (\texttt{threshold.py}) this leaves the orders $5$--$15$, $17$--$21$, $23$, $26$, $28$--$30$, $33$ and $35$. For these we assume $\alpha\ge a$, fix an independent $a$-set $A$, put $B=V\setminus A$ and $b=n-a$, and give $A$ the $a$ odd multiples of $3$.

\emph{Orders $n\le7$.} Here $N\le13$, so only multiples of $3$ conflict, and they are on $A$.

\emph{Orders $8\le n\le10$.} The conflicts are among $3,9,15$ and between $5$ and $15$. It suffices to find $x\in A$ and $y\in B$ non-adjacent, and to put $15$ at $x$ and $5$ at $y$. Suppose this fails for every independent $3$-set. Then every vertex of a triangle of $\overline G$ is adjacent in $G$ to all vertices outside the triangle. So every triangle of $\overline G$ is a component of $\overline G$, and $\overline G$ has at most $3+\lfloor b^2/4\rfloor$ edges by Mantel's theorem on the rest; further triangle components only lower this count. This is fewer than $\binom n2-(n+10)$ for $n=8,9,10$ (namely $9<10$, $12<17$ and $15<25$), contradicting $m\le n+10$.

\emph{Orders $n=11,12$.} The conflicts are among $3,9,15,21$, between $5$ and $15$, and between $7$ and $21$. At least $4b-m\ge4b-(n+10)$ cross pairs between $A$ and $B$ are non-edges, namely at least $7$ and $10$. If two of them are disjoint, put $15,5$ on one and $21,7$ on the other. Otherwise they form a star. A star centred in $B$ has at most $4$ edges, and a star centred in $A$ at most $b$. So $n=11$ and some $x\in A$ is non-adjacent to all of $B$, hence isolated, while the other three vertices of $A$ are adjacent to all of $B$. Then $m\ge21$ and $c\ge2$, so $r\ge12$, a contradiction.

\emph{The remaining fifteen orders} $13$--$15$, $17$--$21$, $23$, $26$, $28$--$30$, $33$ and $35$. Choose $A$ to maximize $x=\sum_{v\in A}d(v)$, the number of edges between $A$ and $B$. Then $G[B]$ has at most $e_B=n+10-x$ edges. List the vertices of $A$ by nondecreasing degree and label them, in this order, by the multiples of $3$ in the sequence
\[
15,45,21,63,33,39,51,57,69,3,9,27,
\]
omitting labels above $N$. Place on $B$, in this order, the labels of the sequence
\[
35,55,65,5,25,7,49,11,13,17,19,23
\]
up to $N$, exchanging $25$ and $7$ at $n=13$; all other labels are universal. Writing the nondecreasing degree vector of $A$ as a nonnegative combination of suffix indicators shows that a label $y$ is excluded by at most
\[
p_y=\Bigl\lfloor x\max_S\frac{|\{z\in S:\gcd(z,y)>1\}|}{|S|}\Bigr\rfloor
\]
vertices of $B$ through $A$, the maximum running over the nonempty suffixes $S$ of the list on $A$.

Suppose $i$ labels have been placed on $B$, the label $z$ having been placed on a vertex with $e_z$ neighbours among the then vacant vertices. For the next label $y$ at least $k=b-i-p_y-\sum_{z:\gcd(z,y)>1}e_z$ vacant vertices are eligible. We require $k>0$ and choose an eligible vertex with the fewest vacant neighbours, $e_y$ say. Charging every edge of $G[B]$ to its first placed endpoint, at most $u=e_B-\sum_ze_z$ edges join vacant vertices. Since the $k$ eligible vertices each have at least $e_y$ vacant neighbours, $ke_y\le2u$, and $e_y\le\min\{u,b-i-1\}$. The program \texttt{threshold.py} branches over all integers $e_y$ allowed by these bounds, for every $(n,x)$ with $0\le x\le n+10$, and uses three refinements.
\begin{enumerate}[label=(\roman*)]
\item If $x<b$, some vertex $w\in B$ has no neighbour in $A$, and $A-v+w$ is independent for every $v\in A$. Maximality of $x$ gives $d(w)\le\min_{v\in A}d(v)\le\lfloor x/a\rfloor$, which bounds the first $e_y$.
\item If the first label $y$ has $ke_y=2e_B>0$, then exactly $k$ vertices are eligible and the other $b-k=p_y$ are isolated in $G[B]$. The second label $y'$ then has an isolated eligible vertex if $p_{y'}<p_y$, so $e_{y'}=0$.
\item From the third placement on, if $y$ conflicts with no later label, the program records zero in place of $e_y$. The chosen vertex need not be isolated. The omitted charge never enters a later exclusion sum, and the larger remaining edge budget admits every actual continuation.
\end{enumerate}
Refinement (iii) is always applied. All branches succeed for all $506$ pairs $(n,x)$: in $477$ of them (iii) alone suffices, $28$ also need (i), and one needs (ii), namely $(n,x)=(18,12)$. The program \texttt{inverse.py} recomputes this backwards, by minimizing the edge budget that a failed branch would require.

\emph{Failure at $r=12$.} Let $\overline G=K_3\cup K_{2,3}$ on eight vertices. Then $G$ has $19$ edges and is connected, so $r=12$, and $\alpha(G)=3=\lfloor9/3\rfloor$. The unique independent triple must carry $3,9,15$, and every other vertex is adjacent to the vertex labeled $15$, leaving no place for $5$. The program \texttt{direct.py} confirms this over all $8!$ labelings. At order $8$ this is the only failure of rank $12$ with $\alpha\ge3$. Indeed $\overline G$ then has a triangle, which by the argument for orders $8\le n\le10$ is a component of $\overline G$, so $G$ is connected and $\overline G$ has $28-19=9$ edges; a second triangle component would leave at most $7$, so the other five vertices carry a triangle-free graph with $6$ edges, which is $K_{2,3}$ by Mantel's theorem. This accounts for the $\binom83\binom52=560$ labeled failures found by \texttt{order8.cpp}.

\subsection{Ranks at most eight}
By part~(b), a graph with $r\le8$ fails exactly when $\alpha<\lfloor(n+1)/3\rfloor$, so the classification is a question about independence numbers alone. By Lemma~\ref{fvbound}, deleting at most $\min\{8,\lfloor(n+16)/5\rfloor\}$ vertices leaves a forest, and a forest has an independent set containing at least half of its vertices. Together with $\alpha\ge1$ this gives
\[
 \alpha\ge\max\Bigl\{1,\Bigl\lceil\tfrac12\bigl(n-\min\{8,\lfloor(n+16)/5\rfloor\}\bigr)\Bigr\rceil\Bigr\}.
\]
The right side is at least $\lfloor(n+1)/3\rfloor$ for every $n$ except $5$, $6$, $8$, $9$, $11$ and $14$: for $n\ge26$ because $(n-8)/2\ge(n+1)/3$, and for $n\le25$ by inspection.
\begin{itemize}[leftmargin=*]
\item At $n=5,6$ the condition is $\alpha\ge2$, so only complete graphs fail; within $r\le8$ this is $K_5$.
\item At $n=9$, $\alpha\le2$ forces at least $36-20=16$ edges by Mantel's theorem, with equality only for $K_4\cup K_5$, of rank $9$.
\end{itemize}
It remains to treat $n=3q+2$ with $q=2,3,4$, where failure means $\alpha\le q$. If $\alpha<q$, then $\overline G$ is $K_q$-free. Tur\'an's theorem gives $m\ge28,25,26$ for $q=2,3,4$, respectively, each exceeding $n+7$. Thus $\alpha=q$. Fix an independent $q$-set $I$. By maximality every outsider has a neighbour in $I$. An independent $(q+1)$-set consists of $j$ independent outsiders together with $q+1-j$ vertices of $I$ not adjacent to them. So $\alpha\le q$ holds exactly when every set of $j\le q+1$ outsiders whose neighbourhoods in $I$ have a union of fewer than $j$ vertices spans an edge.

The program \texttt{cores.cpp} enumerates the edge-minimal graphs with this property and rank at most $8$. It branches on the first available pair of the first violated constraint and forbids the earlier pairs. The program \texttt{catalog.py} adds edges one at a time up to rank $8$ and removes isomorphic copies by exact colour refinement and individualization. The minimal graphs are $K_4\cup K_4$, $K_3\cup K_5$, $B_{32111}$ and $B_{22211}$ at order $8$; $K_3\cup K_4\cup K_4$, $K_3\cup K_3\cup K_5$ and $K_4\cup B_{22111}$ at order $11$; and $K_3\cup K_3\cup K_4\cup K_4$ at order $14$. Here $B_s$ is the complement of a five-cycle blown up by independent sets of the successive sizes in $s$. The file \texttt{catalog.txt} lists $98$ graphs of orders $8,11,14$. The program \texttt{export.py} adds $K_5$ at rank $6$. The complete catalog consists of $3$, $11$ and $85$ graphs of ranks $6$, $7$ and $8$, of orders as in the following table.
\[
\begin{array}{c|cccc}
\text{rank}\backslash\text{order}&5&8&11&14\\\hline
6&1&2&-&-\\
7&-&4&7&-\\
8&-&9&40&36
\end{array}
\]
The labeled totals are checked independently. At order $8$, \texttt{classification.cpp} runs over all $2^{28}$ labeled graphs and finds $595$, $5096$ and $31\,360$ failures of ranks $6$, $7$ and $8$. At order $11$, \texttt{eleven.cpp} counts by neighbourhood types on an independent triple. At order $14$, \texttt{recount.py} counts $K_3\cup K_3\cup K_4\cup K_4$ with a forest of bridges between its components. All three agree with the totals $\sum n!/|\mathrm{Aut}|$ of the catalog, and \texttt{direct.py} rereads the exported graph6 lists independently.

An enumeration by a different method confirms the catalog. The generator \texttt{geng} of nauty~\cite{McKayPiperno} builds every graph vertex by vertex, each intermediate graph being an induced subgraph of the final one. Since $\alpha$ cannot increase on passing to an induced subgraph, rejecting every intermediate graph with $\alpha>\lfloor(n+1)/3\rfloor-1$ loses no graph with $\alpha<\lfloor(n+1)/3\rfloor$. Run this way for every order $n\le28$ with at most $n+7$ edges, \texttt{geng} finds graphs of rank at most $8$ only at the orders $5$, $8$, $11$ and $14$, namely $1$, $15$, $47$ and $36$ of them. They coincide with the $99$ catalog graphs under canonical labelling, and nauty's automorphism group orders reproduce the labeled totals. Wherever unpruned generation is feasible ($n\le12$), it gives the same lists.

Every graph with $r\le5$ is odd prime because no catalog graph has rank below $6$. This proves Corollary~\ref{cycles}.

\section{Unicyclic graphs and other families}\label{families-sec}

\begin{proof}[Proof of Corollary~\ref{unicyclic}]
Let $u$ meet every cycle of $G$, so that $H=G-u$ is a forest. If $n\le6$, put $1$ at $u$ and, when $9$ is a label, put $3$ and $9$ on two non-adjacent vertices of $H$ (which has at least four vertices). Otherwise put a larger colour class of each component of $H$ into $A$. Then $E(H)\le h\le n$ by Lemma~\ref{excess}(c), and Theorem~\ref{apex}(i) with $U=\{u\}$ applies; its proof gives $u$ the label $y_1=1$. In a unicyclic graph every vertex of the cycle meets every cycle, and in a tree every vertex does.
\end{proof}

For $n\ge5$ Corollary~\ref{unicyclic}, including the label $1$ at $u$, also follows from Theorem~\ref{sharpfeedback} by a route that does not use the order of the construction. Join $u$ to every vertex not adjacent to it. Every cycle of the new graph still meets $u$, so its feedback vertex number is at most $1\le P-1$ and it has an odd prime labeling. There $u$ is adjacent to all other vertices, so it carries a universal label (Lemma~\ref{universal}). Exchanging this label with $1$, which is also universal, and deleting the added edges gives the required labeling of $G$. The proof above needs only the general split. Corollary~\ref{unicyclic} contains Theorem~\ref{main}, since joining two non-adjacent vertices of a tree of order at least three gives a unicyclic graph and odd primality passes to spanning subgraphs. For orders $3$ through $14$, \texttt{unicyclic.py} pairs one representative of each tree isomorphism class with each of its non-edges. It adds that edge and tests the labeling with each cycle vertex as $u$. The $379\,013$ pairs cover all $61\,131$ connected unicyclic graphs up to isomorphism, since deleting a cycle edge leaves a spanning tree. The program \texttt{unicyclic\_classes.py} confirms this count by canonical forms and by a P\'olya count over the dihedral group; among the distinct graphs there are $256\,047$ choices of a cycle vertex, in $227\,548$ classes up to automorphism.

\begin{proof}[Proof of Corollary~\ref{families}]
(a) Let every vertex of $Y$ have degree at most two. If $|Y|\ge|X|$, take $A=Y$, so that $E\le|Y|\le n$. Otherwise take $A=X$; then $E\le\sum_{v\in X}d(v)=\sum_{v\in Y}d(v)\le2|Y|<n$. When one new vertex is inserted on each edge of a loopless multigraph, $Y$ consists of the new vertices, which have degree two; parallel edges give distinct new vertices. Longer subdivisions need not be bipartite: replacing the edges of a triangle by paths of lengths $2$, $2$ and $3$ gives $C_7$.

(b) Lemma~\ref{excess}(d) gives $E\le m-N_+/2\le N_+\le n$. Subcubic graphs have $2m\le3N_+$. For the other classes, sum over blocks: a block of order $b'$ has at most $3(b'-1)/2$ edges. This holds for a bridge; for an even cycle; for a $2$-connected outerplanar block of girth at least four, by Euler's formula with outer face of length $b'$ and inner faces of length at least four; and for a planar block of girth at least six, with all faces of length at least six. Since $\sum(b'-1)\le N_+$ over all blocks, $m\le\tfrac32N_+$.

(c) $GP(s,k)$ is cubic, and it is bipartite when $s$ is even and $k$ is odd: colour $u_i$ and $v_i$ by $i$ and $i+1$ modulo two.
\end{proof}

\section{Verification}\label{verification}
The authors used OpenAI's ChatGPT and Anthropic's Claude to help write the verification programs and OpenAI's ChatGPT and Codex to help test them. The supplied code checks the inequalities and graph enumerations below without AI. Exact model versions were not recorded.

The supplement \texttt{Odd\_Prime\_Trees\_V31\_Supplement.zip} accompanies this paper. Check \texttt{SHA256SUMS}. Run \texttt{verify.py}, \texttt{crosscheck.py} and \texttt{independent\_audit/\allowbreak run\_independent.py} with Python~3. The $34$ checks took about 30 minutes on Linux (AMD EPYC 9V74, nine logical processors, Python 3.12, GCC 14), including compilation with undefined-behaviour checks. Outputs must match the stored records byte for byte. Here \emph{independent} denotes separate implementations based on the proofs. The last three checks run separately with nauty 2.8.8, NetworkX or mpmath.

{\footnotesize\setlength{\LTpost}{0pt}\renewcommand{\arraystretch}{0.91}
\begin{longtable}{>{\raggedright\arraybackslash}p{4.1cm}>{\raggedright\arraybackslash}p{10.85cm}}
\toprule
Program & Role\\
\midrule
\endfirsthead
\toprule
Program & Role\\
\midrule
\endhead
\bottomrule
\endlastfoot
\multicolumn{2}{l}{\emph{Primary certificates} (\texttt{verify.py})}\\
\texttt{tiny.py} & Lemma~\ref{tinylemma} for $n\le216$, universality on $U$, the balanced cuts\\
\texttt{audit.py}, \texttt{challenge.py} & small orders, final matchings and ordered forbidden sets, the three-slot exception, the order-eight obstruction and negative controls\\
\texttt{finite.cpp} & Proposition~\ref{rank} and~\eqref{cofactor} on $[217,n_*]$\\
\texttt{exact.c} & the same with exact rational weights and thresholds\\
\texttt{bounds.py} & prime counts and the analytic constants of Section~\ref{large}\\
\texttt{head.py}, \texttt{second\_head.py} & the cells of Lemma~\ref{many}; the second program uses finer cells and weaker constants\\
\texttt{blocks.cpp}, \texttt{middle.cpp}, \texttt{forest.cpp} & Proposition~\ref{forestrange} on $[50001,n_*]$, $[601,50000]$ and $[5,600]$\\
\texttt{threshold.py} & the exceptional orders and the $506$ budgets of Section~\ref{cyclerank}\\
\texttt{cores.cpp}, \texttt{catalog.py}, \texttt{classifi\-cation.cpp}, \texttt{eleven.cpp}, \texttt{recount.py} & the classification of ranks at most eight and its labeled counts\\
\texttt{rank.py} & an alternative reduction of the orders in Section~\ref{cyclerank}, by Theorems~\ref{apex} and~\ref{sharpfeedback}\\
\midrule
\multicolumn{2}{l}{\emph{Cross-checks} (\texttt{crosscheck.py})}\\
\texttt{independent.cpp} & Proposition~\ref{forestrange} on $[50001,n_*]$ with exact weights and binary bins\\
\texttt{reverse.cpp} & Proposition~\ref{forestrange} on $[601,50000]$ with a global order and forward counts\\
\texttt{witness.cpp} & replays the $51$ transpositions of \texttt{forest.cpp} from \texttt{swaps.dat}\\
\texttt{inverse.py}, \texttt{direct.py} & the budgets backwards; the graph6 catalog and the rank-twelve example\\
\texttt{historical\_*.py} & an alternative degree-cap argument for the budgets, not needed here\\
\texttt{order8.cpp} & every labeled graph of order $5$ to $8$: the failures by rank, the criterion of Corollary~\ref{cycles}(b) and the threshold of Theorem~\ref{sharpfeedback}\\
\texttt{unicyclic.py} & the labeling of Corollary~\ref{unicyclic} on all connected unicyclic graphs of order at most $14$\\
\midrule
\multicolumn{2}{l}{\emph{Independent audit} (\texttt{independent\_audit}; the first seven run by \texttt{run\_independent.py})}\\
\texttt{lemma37\_check.py} & Lemma~\ref{tinylemma} for $n\le216$, universality on $U$, the balanced cuts\\
\texttt{budget\_check.py} & the exceptional orders and the $506$ budgets of Section~\ref{cyclerank}\\
\texttt{prop51\_small.c} & Proposition~\ref{forestrange} on $[5,600]$, with its own exchanges\\
\texttt{prop51\_middle.c} & Proposition~\ref{forestrange} on $[601,60\,000]$ at every order, and Lemma~\ref{sparse} from $31\,124$ on\\
\texttt{prop51\_large.c} & Proposition~\ref{forestrange} on $[50\,001,n_*]$: Lemma~\ref{sparse} on blocks with an exact grid\\
\texttt{small\_checks.py} & elementary facts of Sections~\ref{prelim}, \ref{finite}, \ref{feedback} and~\ref{cyclerank}\\
\texttt{unicyclic\_classes.py} & the $61\,131$ connected unicyclic graphs covered by \texttt{unicyclic.py}: canonical forms and a P\'olya count\\
\texttt{alpha\_enum.py} & the enumeration of Section~\ref{cyclerank} with nauty's \texttt{geng}, and the comparison with the catalog\\
\texttt{catalog\_check.py} & each catalog graph: rank, independence number, non-isomorphism, labeled totals\\
\texttt{analytic\_check.py} & the constants of Lemma~\ref{generalbound} and Section~\ref{large}\\
\end{longtable}
}

\enlargethispage{12pt}
\noindent\textbf{Funding.} This research did not receive any specific grant from funding agencies in the public, commercial, or not-for-profit sectors.

\noindent\textbf{Competing interests.} The authors declare that they have no competing interests.

\noindent\textbf{Data availability.} All code and data needed to reproduce the computations are in the accompanying supplement~\cite{TreesData} described in Section~\ref{verification}, available on Zenodo at \href{https://doi.org/10.5281/zenodo.25698626}{doi:10.5281/zenodo.25698626}.

\noindent\textbf{Author contributions and use of AI.}
In 2026 the authors used ChatGPT and Codex for literature review, ChatGPT and Claude for proof development and drafting, and Claude and Muse for critical review. Section~\ref{verification} describes their use of AI for code. Both authors reviewed and edited the manuscript, checked the arguments and take full responsibility for the mathematics, code and final text.

\end{document}